\documentclass{article}
\usepackage{graphicx} % Required for inserting images

\usepackage{amsthm,amssymb,amsmath,enumerate,graphicx, tikz, comment}
\usepackage{setspace}
\usepackage{comment}
\usepackage{xcolor}

\usepackage[square,numbers]{natbib}

\usepackage{caption}

\newtheorem{theorem}{Theorem}[section]

\newtheorem{lemma}[theorem]{Lemma}
\newtheorem{observation}[theorem]{Observation}

\newtheorem{claim}[theorem]{Claim}
\newtheorem{conjecture}[theorem]{Conjecture}

\newtheorem{definition}[theorem]{Definition}

\newtheorem{notation}[theorem]{Notation}

\newtheorem{example}[theorem]{Example}

\newtheorem{remark}[theorem]{Remark}

\newtheorem*{notation*}{Notation}
\newtheorem*{remark*}{Remark}
\newcommand{\st}{\operatorname{st}}

\newenvironment{lemmaproof} {\begin{proof}[Proof of Lemma] } {\end{proof}}

\newcommand{\F}{\mathcal{F}}

\newcommand{\M}{\mathcal{M}}

\newcommand{\cn}{\mathcal{N}}
\newcommand{\cm}{\mathcal{M}}
\newcommand{\C}{\mathcal{C}}
\newcommand{\cp}{\mathcal{P}}
\newcommand{\cq}{\mathcal{Q}}

\newcommand{\ch}{\mathcal{H}}

\newcommand{\RR}{\mathbb{R}}

\begin{document}

\title{The chromatic number of the intersection of matroids}
\author{%
Ron Aharoni\thanks{\raggedright Department of Mathematics, Technion, Haifa, Israel.
  \texttt{raharoni@gmail.com}}
\and
Eli Berger\thanks{\raggedright Department of Mathematics, Haifa University, Haifa, Israel.
  \texttt{berger.haifa@gmail.com}}
\and
Attila Jo\'{o}\thanks{\raggedright Department of Mathematics, Technion, Haifa, Israel.
  \texttt{balamud21@gmail.com}}
\and
Dani Kotlar\thanks{\raggedright Computer Science Department, Tel-Hai University, Kiryat
  Shmona, Israel. \texttt{dannykot@telhai.ac.il}}
\and
Ran Ziv\thanks{\raggedright Computer Science Department, Tel-Hai University, Kiryat
  Shmona, Israel. \texttt{ranzivziv@gmail.com}}%
}
\date{December 2026}

\maketitle
\begin{abstract}
  We prove an upper bound on the edge-covering number of the intersection of matroids, in terms of the edge-covering numbers of the individual matroids.
 \end{abstract}

 \section{Introduction}
 
\begin{definition}
    For a hypergraph $\ch$ let $\rho(\ch)$, the {\em chromatic number} (or {\em edge covering number}) of $\ch$, be the minimal number of edges covering its ground set. 
\end{definition}

\noindent        
We prove: 
\begin{theorem}\label{thm:main}
For any $k$ matroids $\M_1, \M_2, \ldots ,\M_k$, 

\begin{equation}\label{eq:main_rho}
    \rho\Big(\bigcap_{i\le k}\M_i\Big) \le\ \sum_{i\le k}(\rho(\M_i)-1)+1.
\end{equation}
\end{theorem}

 Note that using the notation $\beta(\ch)=\rho(\ch)-1$ simplifies the statement: the theorem then says that $\beta$ is sub-additive with respect to intersection of matroids. 
 \begin{equation}\label{eq:main_beta}
     \beta\Big(\bigcap_{i\le k}\M_i\Big) \le\ \sum_{i\le k}\beta(\M_i).
 \end{equation}

\begin{remark}
    Here is a piece of intuition regarding why $\beta$ is more directly relevant than $\rho$. Consider the case that each $\M_i$ is a partition matroid defined by a partition $\pi_i$. For each $i\le k$ define a graph $G_i$ by putting a clique on each part of $\pi_i$, and let $G=\bigcup_{i \le k} G_i$. Then $\rho(\bigcap_{i\le k} \M_i)=\chi(G)$, while 
    $\Delta(G)\le \sum_{i \le k} \beta(\M_i)$, and hence $\chi(G)\le \sum_{i \le k}\beta(\M_i)+1$. 
        \end{remark}

The original motivation for our investigations can be traced to a famous conjecture of Rota.
\begin{conjecture}[Rota \cite{huangRota}]\label{rota}
Let $\M$ be a matroid of rank $n$, let $(B_1, \ldots ,B_n)$ be a partition of its ground set $V$ into bases, and let $\cp$ be the partition matroid whose parts are $B_1, \ldots, B_n$.
Then $\rho(\cm\cap \cp)=n$. 
\end{conjecture}
      
\begin{definition}
    Given a system $(V_1, \ldots ,V_m)$ of sets, a {\em transversal} is the range of a choice function $f:\{V_1,\ldots ,V_m\}\to\bigcup_{i \le m}V_i$ satisfying $f(V_i) \in V_i$ for every $i \le m$. If $\operatorname{Im}(f) \in \C$ for a given complex $\C$, then we call $\operatorname{Im}(f)$ a $\C$-transversal. Unless otherwise stated, we shall assume that $f$ as above is injective.
\end{definition}
         
In this terminology, Conjecture \ref{rota} is:
     \begin{conjecture}
         Let $B_1, \ldots, B_n$ be disjoint bases of a matroid $\M$ of rank $n$. There exist $n$ pairwise disjoint $\M$-transversals.
     \end{conjecture}
In other words, the $n^2$ elements of the $n$ bases can be partitioned into $n$ $\M$-transversals.  
     \begin{remark}
         The disjointness condition is not a real restriction. In case of overlaps, replace the overlapping elements by disjoint, parallel ones.  
     \end{remark}

The conjecture is known asymptotically:

\begin{theorem}[Montgomery--Sauermann \cite{montgomery2025}]
    In the above setting there exist $n-o(n)$ disjoint independent transversals.
\end{theorem}

Tackling a hard problem can be done by considering special cases, but there is also the opposite approach: generalizing. Generalizations breed insights. In the case of Rota's conjecture, we can make life harder, by first scrambling the $n^2$ elements (counted with multiplicity) of $\bigcup B_i$, namely re-distributing them in an arbitrary fashion among $n$ parts, each of size $n$. How many sets belonging to both $\M$ and $\cp$, the new partition matroid, are needed to cover all elements? Obviously, $\rho(\M)=\rho(\cp)=n$, and we are asking whether $\rho(\M \cap \cp)=n$. Taking another daring leap, we may ask it for a general matroid:
if $\rho(\M)=\rho(\cn)=n$, is it true that 
$\rho(\cm\cap \cn)=n$? Example \ref{basicexample} below shows that this is too daring.

\begin{example}\label{basicexample}
    Let $\cp$ be a partition matroid on $E(K_4)$, whose three parts are the three perfect matchings of $K_4$, and let $\cm$ be the graphic matroid on $E(K_4)$. Then $\rho(\cp)=\rho(\cm)=2$, while $\rho(\cp \cap \cm)=3$. The last fact follows from the observation that the only sets of 3 edges belonging to both matroids are the four stars.
\end{example}

Yet, perhaps we are not far from the truth. If we allow a slack of $1$, the inequality may be true for any pair of matroids:

\begin{conjecture}[Aharoni--Berger \cite{matcomp}]\label{aberger}
   If $\cm, \cn$ are two matroids on the same ground set, then $\rho(\cm \cap \cn) \le \max\big( \rho(\cm), \rho(\cn)\big )+1$.
\end{conjecture}
Or even the stronger:
\begin{conjecture}[Aharoni--Berger \cite{matcomp}]\label{aberger2}
    $\rho(\cm \cap \cn) \le \max\big( \rho(\cm), \rho(\cn) +1\big)$.
\end{conjecture}

In \cite{matcomp} it was proved (using topology) that $\rho(\cm \cap \cn) \le 2\max\big( \rho(\cm), \rho(\cn)\big )$.
In a recent paper \cite{quadruple}, this was improved to $\rho(\cm \cap \cn) \le 2\max\big( \rho(\cm), \rho(\cn)\big )-1$.
A more sophisticated topological method was used in \cite{BergerGuo} to prove that for any two matroids $\M,~ \cn$ there holds 
$\rho(\cm \cap \cn) \le \rho(\cm)+\rho(\cn)$. A special case of our main result (proved without the use of topology) is:
$$\rho(\cm \cap \cn) \le \rho(\cm)+ \rho(\cn)-1.$$
This improves on the first and the third of the bounds above, and on the second whenever $\rho(\cm)\neq\rho(\cn)$.

\begin{remark}\label{rem:dictionary}
It is not easy to come by examples of intersections of matroids on the same ground set. In all examples discussed in this paper the intersected matroids, with at most one exception in each example, are partition matroids. Imposing a partition on the ground set of a matroid is easily visualized and handled, other structures are harder to consider. In particular, the only example discussed  of the intersection of more than two matroids is the intersection of many partition matroids. The intersection of $k$ partition matroids is the matching complex  of a $k$-partite hypergraph. Each side defines a partition matroid on the edges, whose parts are the stars at each vertex in that side. A matching in this hypergraph is represented by at  most one edge from each star. 
\end{remark}

     \subsection{The fractional version}
    
The fractional covering number $\rho^*(H)$ of a hypergraph $H$ is the minimum of
$\sum_{e \in E(H)} f(e)$, 
over all functions $f:E(H) \to \mathbb{R}_{\ge 0}$ 
such that $\sum_{e\ni v}f(e) \ge 1$ 
for all $v \in V(H)$. So, we cover vertices by fractions of edges.

For a complex $\C$, regarded as a hypergraph whose edges are its faces, $\rho(\C)$
and $\rho^*(\C)$ are what \cite{ABGK2025} calls the chromatic number $\chi(\C)$
and the fractional chromatic number $\chi^*(\C)$: a set of faces covering the
ground set is called there a coloring by $\C$, and a function $f$ as above a
fractional coloring. We keep the notation $\rho,\rho^*$ throughout, also when
quoting results of \cite{ABGK2025} stated there in terms of $\chi,\chi^*$.

Edmonds \cite{Edmonds1965} proved:

\begin{theorem}\label{roundedrho*}
    If $\M$ is a matroid then $\rho(\M)=\lceil \rho^*(\M)\rceil$. 
\end{theorem}

In \cite{matcomp} it was proved that 

\begin{theorem}\label{fracmax}

 $\rho^*(\M\cap \cn) =\max\big(\rho^*(\cm), \rho^*(\cn)\big)$ for any two matroids $\M, \cn$.
    \end{theorem}
    
    In 
\cite{ABGK2025} it was noted that this easily follows from a theorem of Edmonds on polytopes of complexes.  
\begin{definition}
    The polytope $P(\C)$ of a complex $\C$ is
        $\operatorname{conv}(\{\mathbf 1_e \mid e \in \C\})$, where $\mathbf 1_e$ denotes the characteristic vector of $e$.
        \end{definition}

Edmonds~\cite{Edmonds1970, edmonds1979} proved:

\begin{theorem}\label{thm:edmondspolytope}
    For any pair $\M,\cn$ of matroids $P(\M\cap \cn)=P(\M)\cap P(\cn)$.
    \end{theorem}
    
    It is explained in \cite{ABGK2025} how Theorem \ref{thm:edmondspolytope} implies Theorem \ref{fracmax}.
    
In fact, it is also possible to go in the other direction, and deduce Theorem \ref{thm:edmondspolytope} from a weighted version of Theorem \ref{fracmax}. By Theorem \ref{fracmax}, a strengthening of Conjecture \ref{aberger} is:

\begin{conjecture}\label{fractional}
    $\rho(\M\cap \cn)\le \rho^*(\M\cap \cn) +1$. 
\end{conjecture}

Since $\rho^*(H)\le \rho(H)$ for every hypergraph $H$, Conjecture \ref{fractional} implies
Conjecture \ref{aberger}. On its face, it is strictly stronger. By Edmonds' theorem
$\rho(\M)=\lceil \rho^*(\M)\rceil$ for a single matroid, so by Theorem \ref{fracmax}
$\max\big(\rho(\M),\rho(\cn)\big)=\big\lceil \rho^*(\M\cap \cn)\big\rceil$. Thus Conjecture
\ref{aberger} bounds $\rho(\M \cap \cn)$ by $\lceil \rho^*(\M\cap \cn)\rceil+1$, while
Conjecture \ref{fractional}, its left-hand side being an integer, bounds it by
$\lfloor \rho^*(\M\cap \cn)\rfloor+1$. The two coincide when $\rho^*(\M\cap \cn)$ is an
integer, and otherwise the latter is smaller by $1$.

This is similar to a conjecture that was open for many years, and has recently been proved in \cite{chen2025proof}. For any hypergraph $H$ let $\operatorname{match}(H)$ be the complex consisting of all matchings (sets of disjoint edges) of $H$.

\begin{theorem}
    If $G$ is a multigraph, then $\rho(\operatorname{match}(G))\le\rho^*(\operatorname{match}(G))+1$.
\end{theorem}

Multigraph matching complexes and intersections of two matroids are similar in spirit, and have a common generalization: $2$-polymatroids. Conjecture \ref{fractional} is false for general $2$-polymatroids (see \cite{AharoniBergerZiv2007}). But both families belong to a special type of $2$-polymatroids, for which the conjecture may be true, see \cite{ronelirani}.

While for a single matroid $\M$ we have $\rho(\M)-\rho^*(\M)<1$, in the conjecture equality may occur - this happens for example in Example \ref{basicexample}. This again mirrors the situation in the multigraph matching complex, in which there are cases in which $\rho-\rho*=1$, for example in the matching complex of the Petersen graph.

\begin{observation}
If $\rho^*(\M\cap \cn) \le 2$ then $\rho(\M\cap \cn)\le 3.$
\end{observation}
\begin{proof}
    If $\rho^*(\M\cap \cn) \le 2$ then clearly $\rho^*(\M), \rho^*(\cn) \le 2$, and hence by Theorem \ref{roundedrho*} $\rho(\M), \rho(\cn) \le 2$. As will be shown below, Conjecture \ref{aberger} is true when $\rho(\M)=\rho(\cn)=2$, and hence $\rho(\M\cap \cn)\le 3$. 
\end{proof}

\section{A coloring result}\label{sec:general}

In this section we prove Theorem~\ref{thm:main}. 
Before the involvement of Claude in the project, we proved the result in the case that $\rho(\M_i)=2$ for all $i \le k$. Claude was presented with that result and its proof. The present proof is a continuation of the same thread of ideas.

\begin{observation}
    The theorem is sharp for every $k$ for which there exists a $k$-uniform projective plane $P_k$. That is, there exist matroids $\M_i, ~i \le k$, for which $\rho(\M_i)=k-1$ for all $i$, and \eqref{eq:main_beta} holds as equality.
\end{observation}

To see this, let $A_k=P_k-v$ for some vertex $v \in V(P_k)$. So, $v$ is removed, and so are all lines going through it. Then $A_k$ is $k$-partite, the sides being the lines going through $v$.
Let $\M_i$ be the partition matroid whose parts are the stars of the vertices in side $i$. $A_k$ is $(k-1)$-regular, so $d:=\rho(\M_i)=k-1$. Since $A_k$ is intersecting, $\rho(\bigcap \M_i)=|E(A_k)|=(k-1)^2=k(d-1)+1$, spelling equality in the theorem.

\begin{proof}[Proof of Theorem \ref{thm:main}]

The proof uses one main tool: an exchange lemma, due independently to
Brylawski~\cite{brylawski1973}, Greene~\cite{greene1973} and Woodall~\cite{woodall1974}.

\begin{lemma}[symmetric exchange]\label{lem:exchange}
Let $U$ and $W$ be bases of a matroid and let $X\subseteq U$. Then there exists $Y\subseteq W$ such that $(U\setminus X)\cup Y$ and $(W\setminus Y)\cup X$ are both bases.
\end{lemma}

Note that necessarily $|Y|=|X|$.

We say that the pair of bases $\big((U\setminus X)\cup Y, ~(W\setminus Y)\cup X \big)$ is obtained from the pair $(U,W)$ by applying the lemma to the triple $(U,X,W)$.

Write $\rho(\M_i)=d_i$. 
By definition, each matroid $\M_i, ~~i \le k$ has a decomposition into $\M_i$-independent sets $A_i^0,A_i^1,\ldots,A_i^{d_i-1}$. A first observation is that we may assume that each $A_i^j$ is a base of $\M_i$. We do this by a reduction process we call {\em padding}.

\begin{lemma}\label{lem:padding-general}
Let $\M_1,\ldots,\M_k$ be matroids on $V$ with $\rho(\M_i)=d_i$. There exist a finite set $D$ disjoint from $V$ and matroids $\M_1',\ldots,\M_k'$ on $V\cup D$ such that $\M_i'$ restricted to $V$ is $\M_i$, and $V\cup D$ is the disjoint union of $d_i$ bases of $\M_i'$, for every $i$. Consequently $\rho(\bigcap_i\M_i)\le\rho(\bigcap_i\M_i')$.
\end{lemma}

\begin{lemmaproof}
Let $M$ be a common multiple of $d_1,\ldots,d_k$ satisfying $M\ge d_i\,\operatorname{rank}(\M_i)$ for all $i$, let $r_i=M/d_i$, and let $D$ be a set of $M-|V|$ new elements. The number $M-|V|$ of these elements is non-negative: since $\rho(\M_i)=d_i$, the set $V$ is the union of $d_i$ independent sets of $\M_i$, each of size at most $\operatorname{rank}(\M_i)$, and hence
\begin{equation}\label{eq:Vsmall}
|V|\ \le\ d_i\,\operatorname{rank}(\M_i)\ \le\ M.
\end{equation}

Fix $i$, and let $\cn_i$ be the direct sum of $\M_i$ with the free matroid on $D$. Since every subset of $D$ is independent in the free matroid, this means that
$$\cn_i=\{S\subseteq V\cup D\mid S\cap V\in\M_i\}.$$
Define $\M_i'$ to be the truncation of $\cn_i$ at level $r_i$, namely
$$\M_i'=\{S\in\cn_i\mid |S|\le r_i\}=\{S\subseteq V\cup D\mid S\cap V\in\M_i,~|S|\le r_i\},$$
which is precisely the system described in the statement of the lemma. A truncation at level $r$ of a matroid $\cn$ is again a matroid, whose rank is $\min(r,\operatorname{rank}(\cn))$. So, in order to conclude that $\operatorname{rank}(\M_i')=r_i$, we have to verify that $\operatorname{rank}(\cn_i)\ge r_i$.

The rank of a direct sum is the sum of the ranks, and the free matroid on $D$ has rank $|D|=M-|V|$, so $\operatorname{rank}(\cn_i)=\operatorname{rank}(\M_i)+M-|V|$. Hence the inequality $\operatorname{rank}(\cn_i)\ge r_i=M/d_i$ to be verified is equivalent to
$$M-\frac{M}{d_i}\ \ge\ |V|-\operatorname{rank}(\M_i),$$
and this holds because
$$M-\frac{M}{d_i}=(d_i-1)\frac{M}{d_i}\ge(d_i-1)\operatorname{rank}(\M_i)\ge|V|-\operatorname{rank}(\M_i).$$
Here the first inequality follows from the choice of $M$, which gives $M/d_i\ge \operatorname{rank}(\M_i)$, and the second from \eqref{eq:Vsmall}. Thus $\operatorname{rank}(\M_i')=r_i$.

Finally, a set $S\subseteq V$ belongs to $\M_i'$ if and only if it belongs to $\M_i$: independent sets of $\M_i$ have at most $\operatorname{rank}(\M_i)\le r_i$ elements, so for them the condition $|S|\le r_i$ is vacuous. So, $\M_i'$ restricted to $V$ is $\M_i$.

Write $V=I_1\sqcup\cdots\sqcup I_{d_i}$ with $I_\ell\in\M_i$ (take a cover of $V$ by $d_i$ independent sets and delete repetitions. Note that some $I_\ell$ may be empty), and partition $D=D_1\sqcup\cdots\sqcup D_{d_i}$ with $|D_\ell|=r_i-|I_\ell|$. This is possible since $|I_\ell|\le \operatorname{rank}(\M_i)\le r_i$ and $\sum_\ell(r_i-|I_\ell|)=d_ir_i-|V|=M-|V|=|D|$. Each $I_\ell\cup D_\ell$ belongs to $\M_i'$ and has $r_i$ elements, so it is a base of $\M_i'$, and these $d_i$ bases partition $V\cup D$.

Finally, if $Q_1,\ldots,Q_m\in\bigcap_i\M_i'$ cover $V\cup D$, then $Q_1\cap V,\ldots,Q_m\cap V$, all belonging to $\bigcap_{i\le k}\M_i$, cover $V$.
\end{lemmaproof}

By Lemma \ref{lem:padding-general}, we may assume that each $A^j_i$ is a base of $\M_i$. To celebrate their promotion, let us change their names to $B_i^j$. 
%$\M_i$-bases $(B_i^0,B_i^1,\ldots,B_i^{d_i-1})$.

  \begin{notation}
         A \emph{partition-system (P-S)} $\cq$ 
is a $k$-tuple $(Q_1, \ldots ,Q_k)$, where each $Q_i$ is an \emph{$\M_i$-partition}, namely an ordered partition $(B_i^0,B_i^1,\ldots,B_i^{d_i-1})$ of $V$ into bases of $\M_i$. We call $B_i^r$ the base of $\M_i$ in \emph{position} $r$. \end{notation}

Let $\cq$ be a partition system. For $v \in V$ let
\begin{equation}\label{def:c_itN}
    s_i(v)=r\ \text{ if }v\in B_i^r,\qquad t(v)=\sum_{i\le k}s_i(v),\qquad N=\sum_{i\le k}(d_i-1),
\end{equation}

so that $0\le t(v)\le N$. The \emph{level sets} of $\cq$ are $L_j=\{v\in V\mid t(v)=j\}$, $j=0,\ldots,N$. They partition $V$ into $N+1$ sets (some possibly empty). 

For $m=1,\ldots,\lfloor N/2\rfloor$ define a function $g_m\colon\{0,\ldots,N\}\to\mathbb{N}$, as

\begin{equation*}
    g_m(x)=\max\big(m-x,\ 0,\ x-(N-m)\big),
\end{equation*}

%as in Theorem~\ref{main} (with $N$ in place of $n$).

 We summarize some immediate properties of $g_m$:
\begin{enumerate}
\item[(G1)] $g_m(x)\ge 0$, and $g_m(x)\ge m-x$ for every $x$.
\item[(G2)] $g_m(x)=m-x$ for $0\le x\le m$. In particular $g_m$ is strictly decreasing on $[0,m]$, and $g_m(m)=0$.
\item[(G3)] $g_m$ is non-decreasing on $[m,N]$, since there $g_m(x)=\max(0,x-(N-m))$.
\item[(G4)] $g_m$ is $1$-Lipschitz: $|g_m(x)-g_m(x')|\le|x-x'|$. Indeed, each of the three functions $x\mapsto m-x$, $x\mapsto 0$ and $x\mapsto x-(N-m)$ is $1$-Lipschitz, and a pointwise maximum of $1$-Lipschitz functions is $1$-Lipschitz, because $|\max_i f_i(x)-\max_i f_i(x')|\le\max_i|f_i(x)-f_i(x')|$.
\item[(G5)] $g_m(N-x)=g_m(x)$.
\end{enumerate} 

For $m=1,\ldots,\lfloor N/2\rfloor$, let

\begin{equation*}
    S_m(\cq)=\sum_{v\in V}g_m(t(v))=\sum_{j=0}^N g_m(j)\,|L_j|.
\end{equation*}

Order the P-Ss lexicographically: the primary key is $S_{\lfloor N/2\rfloor}$, the next
one is $S_{\lfloor N/2\rfloor-1}$, and so on down to $S_1$. 
So, $\cq'\preceq\cq$ means that either $S_m(\cq')=S_m(\cq)$ for all $m\le N/2$, or else
$S_m(\cq')<S_m(\cq)$ for the largest $m\le N/2$ at which the two differ. 
Let $\cq$ be maximal in this order and let $L_j, ~0\le j\le N$, be its level sets.

\medskip

Since $\bigcup_{j =0}^NP_j=V$, Theorem~\ref{thm:main} will follow once we prove

\begin{claim}\label{clm:general1}
 $L_j\in\bigcap_{i\le k}\M_i$ for every $j\in\{0,\ldots,N\}$.
\end{claim}

Before proving the claim, let us pause to illustrate these notions in the simplest non-trivial case, $k=2, d_1=d_2=2$, as originally handled in \cite{ronelirani}. Here 
$N=d_1-1+d_2-1=2$. $g_1(0)=g_1(2)=1, g_1(1)=0$. Also, 
$L_0=B_1^0  B_2^0, ~~L_1=B_1^1  B_2^0\cup B_1^0  B_2^1, ~~ L_2=B_1^1 B_2^1$ (we omit the $\cap$ sign, as is sometimes done).

So $S_1(\cq)=g_1(0)|L_0|+g_1(1)|L_1|+g_1(2)|L_2|=|L_0|+|L_2|$. So, we look at $\cq$ maximizing $|L_0|+|L_2|$, which means that the ``trace'' $|B_1^0  B_2^0|+|B_1^1B_2^1|$ is maximal.

Since $L_0=B_1^0 B_2^0$, the claim is true for $j=0$, and since $L_2=B_1^1  B_2^1$, it is true for $j=2$.  It remains to be shown that $L_1=B_1^1B_2^0 \cup B_1^0B_2^1$ is in $\M_1 \cap \M_2$. 
We show that $L_1 \in \M_1$. The argument for $\M_2$ is similar. 

Let $X=B_1^0B_2^1 = L_1\cap B_1^0$. 
Applying the exchange lemma to the pair $(B_1^0,X)$, 
we deduce the existence of a set $Y\subseteq B_1^1$ of size $|X|$ such that $B_1^0-X+Y$ and $(B_1^1)'=
B_1^1-Y+X$ are bases of $\M_1$. 
The partition $(B_2^0, B_2^1)$ is unchanged. Let $L'_0$, $L'_1$ and $L'_2$ be the new level sets obtained as a result of this exchange.

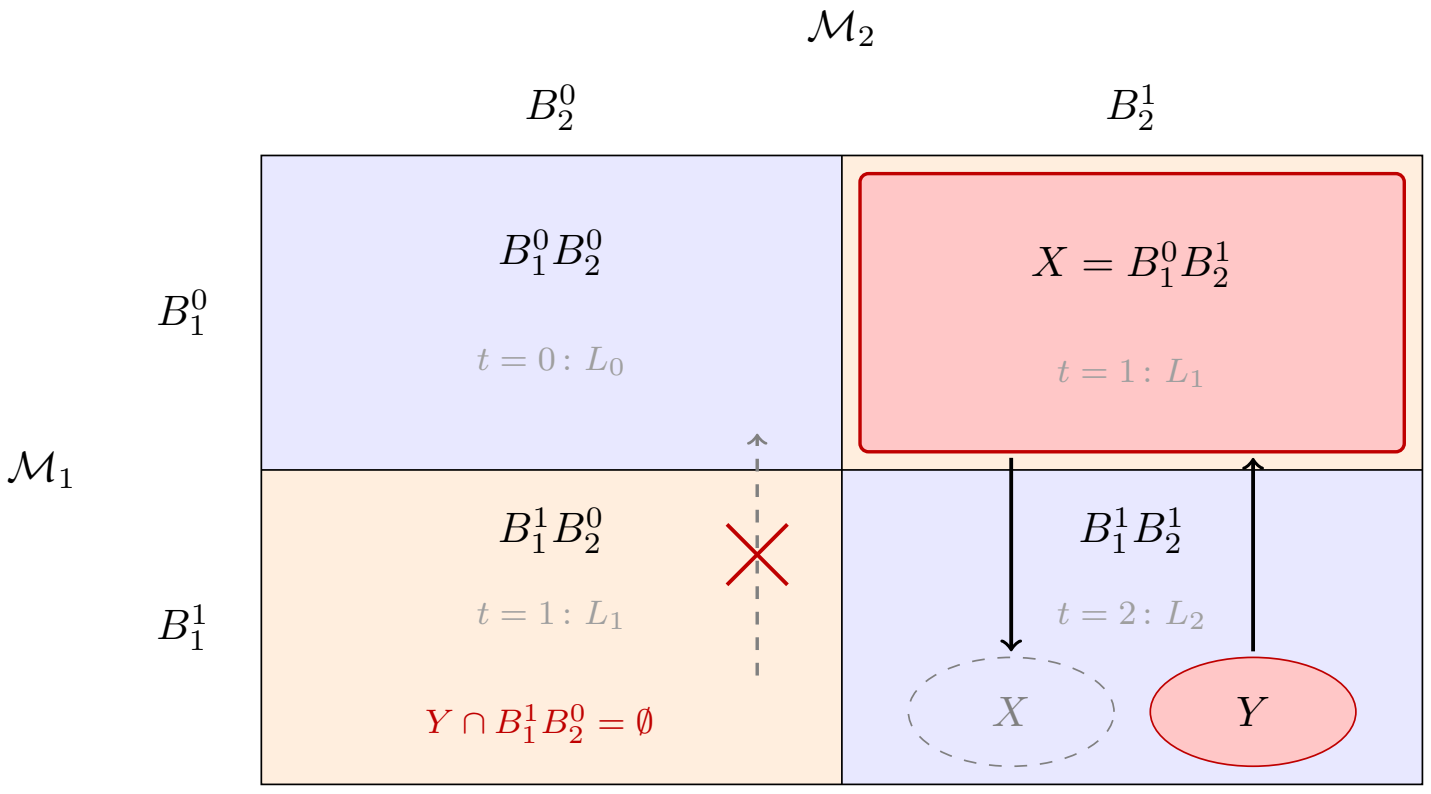
\begin{figure}[!ht]
\centering
\scalebox{0.8}{%
\begin{tikzpicture}[x=1mm,y=1mm,line width=0.4pt]
  \def\w{48}\def\h{26}
  % cells, shaded by level set
  \fill[blue!9]    (0,\h) rectangle (\w,2*\h);
  \fill[blue!9]    (\w,0) rectangle (2*\w,\h);
  \fill[orange!13] (\w,\h) rectangle (2*\w,2*\h);
  \fill[orange!13] (0,0) rectangle (\w,\h);
  \draw (0,0) rectangle (2*\w,2*\h);
  \draw (\w,0) -- (\w,2*\h);
  \draw (0,\h) -- (2*\w,\h);
  % headers
  \node at (\w,2*\h+10.5) {$\M_2$};
  \node at (0.5*\w,2*\h+4) {$B_2^0$};
  \node at (1.5*\w,2*\h+4) {$B_2^1$};
  \node[left] at (-14,\h) {$\M_1$};
  \node[left] at (-3,1.5*\h) {$B_1^0$};
  \node[left] at (-3,0.5*\h) {$B_1^1$};
  % X is the whole of its cell
  \draw[fill=red!22,rounded corners=2pt,draw=red!75!black,line width=0.8pt]
        (49.5,27.5) rectangle (94.5,50.5);
  % cell contents
  \node at (24,44) {$B_1^0B_2^0$}; \node[gray!75] at (24,35) {\footnotesize $t=0$\,:\ $L_0$};
  \node at (72,43) {$X=B_1^0B_2^1$}; \node[gray!75] at (72,34) {\footnotesize $t=1$\,:\ $L_1$};
  \node at (24,21) {$B_1^1B_2^0$}; \node[gray!75] at (24,14) {\footnotesize $t=1$\,:\ $L_1$};
  \node at (72,21) {$B_1^1B_2^1$}; \node[gray!75] at (72,14) {\footnotesize $t=2$\,:\ $L_2$};
  % where X ends up
  \draw[dashed,gray] (62,6) ellipse (8.5 and 4.5); \node[gray] at (62,6) {$X$};
  % Y: only a part of its cell
  \draw[fill=red!22,draw=red!75!black] (82,6) ellipse (8.5 and 4.5); \node at (82,6) {$Y$};
  % the exchange: all of X goes down, Y comes up
  \draw[->,line width=0.9pt] (62,27) -- (62,11);
  \draw[->,line width=0.9pt] (82,11) -- (82,27);
  % no element of Y lies in this cell
  \node[red!75!black] at (23,5) {\footnotesize $Y\cap B_1^1B_2^0=\emptyset$};
  \draw[->,dashed,gray,line width=0.8pt] (41,9) -- (41,29);
  \draw[red!75!black,line width=0.9pt] (38.5,16.5) -- (43.5,21.5);
  \draw[red!75!black,line width=0.9pt] (38.5,21.5) -- (43.5,16.5);
\end{tikzpicture}}
\caption{The case $k=2$, $d_1=d_2=2$. The rows are the two bases of $\M_1$, the
columns the two bases of $\M_2$, and each cell is labelled by its value of $t$ and
by the level set to which it belongs. The shaded diagonal $L_0\cup L_2$ is what $S_1$
measures. Only the partition of $\M_1$ is changed, so every element keeps its
column and moves vertically. The exchange moves $X=B_1^0B_2^1$ down into $B_1^1$,
raising $S_1$ by $|X|$, and sends a set $Y\subseteq B_1^1$ of the same size
upwards. Note that $X$ is the whole of the cell $B_1^0B_2^1$, while $Y$ is in
general only a part of $B_1^1B_2^1$. A single element of $Y$ taken from $B_1^1B_2^0$ would land in $L_0$ and raise
$S_1$ further, which maximality forbids. Hence $Y\cap B_1^1B_2^0=\emptyset$, and the
whole of $Y$ lies in $B_1^1B_2^1$. Hence, $B_1^1B_2^0$ is untouched, and
$(B_1^1)'\supseteq B_1^1B_2^0\cup X=L_1$.}
\label{fig:22}
\end{figure}

Adding $X$ to $B_1^1$ towards constructing $(B_1^1)'$ results in $|L'_2|=|(B_1^1)'B_2^1|$ increasing by $|X|$ compared to $|L_2|=|B_1^1B_2^1|$. By the maximality assumption, this must be compensated by a decrease of the same amount, namely $|Y|=|X|$, through the removal of $Y$ from $B_1^1$. So, each member of $Y$ contributes to this decrease, meaning that $Y\subseteq B_1^1B_2^1$. Thus, $B^1_1 \setminus Y \supseteq B_1^1B_2^0$, which means that $(B_1^1)'\supseteq B_1^1B_2^0$, so $L_1=X \cup B_1^1B_2^0 \subseteq (B_1^1)'$, implying that $L_1 \in \cm_1$. A similar argument yields that $L_1 \in \cm_2$. 
Since $V=L_0 \cup L_1 \cup L_2$ it follows that $\rho(\M_1 \cap \M_2)\le 3$.

\begin{observation}
It suffices to prove Claim \ref{clm:general1} for $j\le\lfloor N/2\rfloor$. 
\end{observation}

%\subsection{Two reductions}

To see this, given a P-S $\cq$, let $\bar\cq$ be the P-S in which every ordered partition is reversed, namely ordered as $(B_i^{d_i-1},\ldots,B_i^0)$. Then $\bar s_i=d_i-1-s_i$, $\bar t=N-t$, $\bar L_j=L_{N-j}$, and $S_m(\bar\cq)=S_m(\cq)$ for all $m$, by the symmetry $g_m(N-x)=g_m(x)$. Since $\cq\mapsto\bar\cq$ is a bijection of the set of P-Ss preserving all keys (the $S_m$), $\bar\cq$ is maximal whenever $\cq$ is. Applying the case $j\le\lfloor N/2\rfloor$ of Claim~\ref{clm:general1} to $\bar\cq$ and $N-j$ yields the claim for $j>N/2$.

\begin{proof}[Proof of Claim \ref{clm:general1}]
The proof for $j \le \lfloor N/2\rfloor$ splits into two cases,
treated separately: the degenerate case $j=0$, and the main case $1\le j\le\lfloor N/2\rfloor$,
which is proved for each such $j$ on its own.
(The case $j=0$ has to be treated apart, since the argument for the main case uses the function $g_j$,
which is defined only for $j\ge1$.)

{\em The case $j=0$.} Since $t(v)=0$ implies that $s_i(v)=0$ for all $i \le k$, we have $L_0\subseteq B_i^0$ for all $i \le k$, so $L_0\in \bigcap_{i \le k}\M_i$.

{\em The case $1\le j\le\lfloor N/2\rfloor$.} Let $i\le k$ and let $j$ be such that $1\le j\le\lfloor N/2\rfloor$. We show that $L_j\in\M_i$. To simplify notation, omit the (fixed) index $i$ from now on, so $d=d_i$ and $B^r=B_i^r$ for $r < d$.
Let
$$X_r=L_j\cap B^r\qquad(r=0,1,\ldots,d-1).$$

Since the $B^r$s partition $V$, $L_j=X_0\cup X_1\cup\cdots\cup X_{d-1}$.

We define inductively a sequence of bases $W_r$ of $\M_i$. First let $W_0=B^0$. Next, for $r=1,2,\ldots,d-1$, in this order, apply Lemma~\ref{lem:exchange} to the bases $B^r$ and $W_{r-1}$, and the subset $X_r\subseteq B^r$. This yields a subset $Y_r\subseteq W_{r-1}$ with $|Y_r|=|X_r|$ such that
$$W_r=(W_{r-1}\setminus Y_r)\cup X_r\qquad\text{and}\qquad B^{r*}=(B^r\setminus X_r)\cup Y_r$$
are bases of $\M_i$. So, for example, 
$W_1=(B^0\setminus Y_1)\cup X_1, ~B^{1*}=(B^1\setminus X_1)\cup Y_1$, $W_2=(W_1\setminus Y_2)\cup X_2, ~B^{2*}=(B^2\setminus X_2)\cup Y_2$, and so on.

Each step replaces the two disjoint sets $W_{r-1},B^r$ by the two disjoint sets $W_r,B^{r*}$ with the same union, so after $d-1$ steps $Q_i^*=(W_{d-1},B^{1*},\ldots,B^{(d-1)*})$ is an $\M_i$-partition. 
Note that just before step $r$, the base $B^r$ is still the original one, since the earlier steps changed only the $W$'s and $B^1,\ldots,B^{r-1}$, and once $B^{r*}$ is formed, it is not altered.

Let $\cq^*$ be the P-S obtained from $\cq$ by replacing the ordered partition of $\M_i$ by $Q_i^*$, while all other partitions into bases of $\M_q$, $q \neq i$, are left unchanged. Thus in $\cq^*$ the base $W_{d-1}$ is in position $0$ and for $r=1,\ldots,d-1$, $B^{r*}$ in position $r$. So, we may denote $B^{0*}=W_{d-1}$.

Let us follow the change in position of the elements of $V$ in the transition from $\cq$ to $\cq^*$. 
An element $v\in V$ has the same $s_{i'}$ in $\cq$ and $\cq^*$ for every $i'\neq i$, so $t^*(v)-t(v)=s_i^*(v)-s_i(v)$, where $s_i^*$ and $t^*$ refer to $\cq^*$ (see \eqref{def:c_itN}).
Note that for $r\ge 1$, an element $x\in B^r\setminus X_r$ stays in $B^{r*}$, and if $x\in B^0\setminus(\cup_{r\ge1}Y_r)$, it stays in $B^{0*}$. So, these elements do not change position. Other elements change their position in the following way:

\begin{itemize}
\item An element $x\in X_r$, $r\ge1$, enters $W_r$ at step $r$. It may leave the $W$-chain at a later step $r'>r$ by belonging to $Y_{r'}\subseteq W_{r'-1}$. If that happens, then $x$ moves into $B^{r'*}$ and stays there until the end. Hence $x$ ends either in position $0$, or in a position $r'>r$. Since $x\in X_r\subseteq L_j$, we have either
    \begin{itemize}
        \item [(a)] $t^*(x)=j-r$, or
        \item [(b)] $t^*(x)=j+(r'-r)$.
    \end{itemize}
\item An element $y\in B^0\cap Y_{r'}$ moves to $B^{r'*}$ at step $r'$ and stays there. Thus,
    \begin{itemize}
        \item [(c)] $t^*(y)=t(y)+r'$.
    \end{itemize}
\end{itemize}
We shall refer to these elements as being of type (a), (b) and (c) accordingly.
Let $a_r$ be the number of type (a) elements of $X_r$, $b_{r,r'}$ the number of type (b) elements of $X_r$ ending in position $r'$, and $c_{r'}$ the number of type (c) elements ending in position $r'$. Then
\begin{equation}\label{eq:counts}
a_r+\sum_{r'>r}b_{r,r'}=|X_r|\qquad\text{and}\qquad \sum_{r<r'}b_{r,r'}+c_{r'}=|Y_{r'}|=|X_{r'}|.
\end{equation}

Fix $m$ with $j\le m\le\lfloor N/2\rfloor$ and let $\Delta_m=S_m(\cq^*)-S_m(\cq)$. Only elements of types (a), (b), (c) contribute to $\Delta_m$, each by $g_m(t^*(v))-g_m(t(v))$.

\begin{itemize}
\item [(a)] A type (a) element of $X_r$ moves from $t=j$ to $t^*=j-r$. Note that $r\le j$, since for $x\in X_r$ we have $r=s_i(x)\le t(x)=j$. Hence $0\le j-r\le j\le m$, so both values belong to $[0,m]$, and by (G2) the contribution to $\Delta_m$ is $(m-(j-r))-(m-j)=r$.

\item [(b)] A type (b) element of $X_r$ ending in position $r'$ moves from $j$ to $j+s$, where $s=r'-r\ge1$. 
By (G1), $g_m(j+s)\ge m-(j+s)$, and by (G2), $g_m(j)=m-j$ since $j\le m$. Hence the contribution is
$$g_m(j+s)-g_m(j)\ \ge\ \big(m-(j+s)\big)-(m-j)\ =\ -s\ =\ r-r'.$$

\item [(c)] A type (c) element ending in position $r'$ moves from $t(y)$ to $t(y)+r'$. Here $t(y)$ may exceed $m$, so we use (G4): $-r'\le g_m(t(y)+r')-g_m(t(y))\le r'$. So, the contribution is at least $-r'$.
\end{itemize}

Therefore, using \eqref{eq:counts},
\begin{align*}
\Delta_m\ &\ge\ \sum_{r\ge1} \Big[ra_r\ +\sum_{r<r'}(r-r')\,b_{r,r'}\Big]\ -\sum_{r'\ge1}r'\,c_{r'}\\
&=\ \sum_{r\ge1}\Big[r|X_r|\ +\sum_{r<r'}\big(-r+(r-r')\big)\,b_{r,r'}\Big]\ -\sum_{r'\ge1}r'\,c_{r'}\\
&=\ \sum_{r\ge1} r\,|X_r|\ -\sum_{r'\ge1}r'\Big(\sum_{r<r'}b_{r,r'}+c_{r'}\Big)\ =\ \sum_{r\ge1} r\,|X_r|-\sum_{r'\ge1}r'\,|X_{r'}|\ =\ 0.
\end{align*}
So
\begin{equation}\label{eq:nonneg1}
\Delta_m\ \ge\ 0\qquad\text{for every } m\in\{j,j+1,\ldots,\lfloor N/2\rfloor\},
\end{equation}
with equality if and only if every type (b) and every type (c) element attains its lower bound.

\medskip

We now apply the maximality assumption in the choice of $\cq$. Since $\cq$ is maximal, $\cq^*\preceq\cq$. We claim that $\Delta_m=0$ for every $m\in\{j,\ldots,\lfloor N/2\rfloor\}$. Otherwise let $m^*$ be the largest $m$ in this range with $\Delta_m\neq0$. Then $S_m(\cq^*)=S_m(\cq)$ for all $m>m^*$, so $m^*$ is the largest key at which the two P-Ss differ, and $\cq^*\preceq\cq$ forces $\Delta_{m^*}<0$, contradicting \eqref{eq:nonneg1}.

In particular, $\Delta_j=0$, so every element of type (b) or (c) attains its lower bound of $g_j(t^*(v))-g_j(t(v))$. We examine what this means.

For a type (b) element, the bound would require $g_j(j+s)-g_j(j)=-s$ for some $s=r'-r\ge1$. But $g_j(j)=0$ and $g_j(j+s)\ge0$, so the left-hand side is non-negative. Hence there are no elements of type (b): \emph{no element of $X_1\cup\cdots\cup X_{d-1}$ is moved out of $W$ once it has entered}, so

\begin{equation}\label{almostthere}
  X_1\cup\cdots\cup X_{d-1}\subseteq W_{d-1}.
\end{equation}

For a type (c) element, the bound requires $g_j(u+r')-g_j(u)=-r'$, where $u=t(y)$ and $r'\ge1$. If $u\ge j$ then $g_j$ is non-decreasing on $[j,N]$ (by (G3)), so the left-hand side is non-negative, a contradiction. Hence $u<j$, i.e.\ $t(y)<j$ and $y\notin L_j$. (In fact, $g_j(u)=j-u$ by (G2), and $g_j(u+r')\ge0$ (by (G1)) give $-r'=g_j(u+r')-g_j(u)\ge0-(j-u)$, implying $u+r'\le j$.) So every element of $B^0$ that leaves $W$ lies outside $L_j$. In other words, 
\begin{equation}\label{there}
    X_0=L_j\cap B^0\subseteq W_{d-1}
\end{equation}

Combining \eqref{almostthere} and \eqref{there} yields that $W_{d-1}\supseteq X_0\cup X_1\cup\cdots\cup X_{d-1}=L_j$. Since $W_{d-1}$ is a base of $\M_i$, $L_j\in\M_i$, as desired. This proves Claim~\ref{clm:general1} for $1\le j\le\lfloor N/2\rfloor$, hence for all $j$.
\end{proof}

Theorem~\ref{thm:main} now follows: the level sets $L_0,\ldots,L_N$ of a maximal P-S are $N+1=\sum_i(d_i-1)+1$ common independent sets covering $V$.
    
\end{proof}
\section{Generalizations of Conjecture \ref{aberger}}
K\"onig's edge-coloring theorem is: 
\begin{theorem}\label{konigcoloring}
For any  two partition matroids, $\M$ and $\cn$, we have $\rho(\cm \cap \cn)=\max(\rho(\M), \rho(\cn))$.    
\end{theorem}
So, two matroids  go for the price of one. Conjecture \ref{aberger} is that for two general  matroids there may be a fine of $1$. 

The following conjecture, if true, is stronger than Theorem~\ref{thm:main} whenever $d>k$:  
\begin{conjecture}\label{mirrork-d}
    For any $k\ge3$ matroids $\M_1,\ldots,\M_k$ on the same ground set $V$ and any $d>0$, if $\rho(\M_i)\le d$ for all $i\le k$ then  
    $$\rho(\bigcap \M_i)\le (k-1)d.$$ 
\end{conjecture}

\begin{remark}
    The restriction to $k\ge3$ is necessary. For $k=2$ the conjecture would read $\rho(\M\cap\cn)\le\max\big(\rho(\M),\rho(\cn)\big)$, which is precisely what Example \ref{basicexample} refutes: the ``fine of $1$'' noted above. For partition matroids, on the other hand, the case $k=2$ is Theorem \ref{konigcoloring}.

    While Theorem \ref{thm:main} is easily proved for uniform $\rho(\M_i)$ in the case of partition matroids, this conjecture is open also for partition matroids.
\end{remark}

A natural generalization of Theorem \ref{konigcoloring} is: 

\begin{conjecture}
    For any partition matroids $\cp_1, \ldots, \cp_k$,
    \[
      \rho\Big(\bigcap_{i \le k}\cp_i\Big) \le (k-1)\max_{i\le k} \rho(\cp_i).
    \]
    
    \end{conjecture}
Throughout, a \emph{$k$-partite} hypergraph is one whose vertex set is
partitioned into sides $V_1,\ldots,V_k$ in such a way that every edge meets each
side in exactly one vertex. In particular all its edges have $k$ elements.

For a hypergraph $H$ we write $\chi_e(H)=\rho(\operatorname{match}(H))$ for its
chromatic index, the least number of matchings covering $E(H)$, and
$\chi_e^*(H)=\rho^*(\operatorname{match}(H))$ for its fractional relaxation.

In hypergraph language this reads: 
    
\begin{conjecture}\label{conj:chie}
    For any  $k$-partite hypergraph $H$,  $\chi_e(H)\le (k-1) \Delta(H)$. 
    \end{conjecture}

  %  We do not even know the fractional version: 

The fractional version of Conjecture~\ref{conj:chie} is true.

\begin{theorem}\label{fracconj}
For any $k$-partite hypergraph $H$, $\ \chi^*_e(H)\le(k-1)\Delta(H)$.
\end{theorem}

We give two proofs. The first goes through the polytopes of the matroids
involved, and obtains the theorem as an  instance of a conjecture of
\cite{ABGK2025} on the polytope of an intersection of matroids. The second is
direct.

Both proofs use the correspondence of Remark~\ref{rem:dictionary}. For a
$k$-partite hypergraph $H$ and $i\le k$, let $\cp_i$ be the partition matroid on
$E(H)$ whose parts are the stars $\st(v)=\{e\in E(H)\mid v\in e\}$ at the
vertices $v$ of the side $V_i$. These do partition $E(H)$, since every edge
meets $V_i$ in exactly one vertex. Then
\begin{equation}\label{eq:dictionary}
  \bigcap_{i\le k}\cp_i=\operatorname{match}(H)
  \qquad\text{and}\qquad
  \max_{i\le k}\rho^*(\cp_i)\le\Delta(H).
\end{equation}

The polytopal picture behind Theorem~\ref{fracconj} is developed in
\cite{ABGK2025}, where the following is conjectured.

\begin{conjecture}[\cite{ABGK2025}, Conjecture 2.2]\label{conj:polytope}
For any $k\ge2$ matroids $\M_1,\ldots,\M_k$ on a common ground set,
\[
  \bigcap_{i\le k}P(\M_i)\ \subseteq\ (k-1)\,P\Big(\bigcap_{i\le k}\M_i\Big).
\]
\end{conjecture}

For $k=2$ this is Theorem~\ref{thm:edmondspolytope}, which gives equality. It is
proved in \cite{ABGK2025} for $k=3$, by way of a result of Linhares, Olver,
Swamy and Zenklusen~\cite{LinharesOlverSwamyZenklusen2020}, and also for
partition matroids. The latter case is the one we shall use. It is not stated
in this form in \cite{ABGK2025}, but it follows at once from two of the results
proved there.

\begin{theorem}\label{thm:partitionpolytope}
Conjecture~\ref{conj:polytope} holds for partition matroids: if
$\cp_1,\ldots,\cp_k$ are partition matroids on a common ground set $V$, then
\[
  \bigcap_{i\le k}P(\cp_i)\ \subseteq\ (k-1)\,P\Big(\bigcap_{i\le k}\cp_i\Big).
\]
\end{theorem}

\begin{proof}
For a $k$-tuple of matroids $\M_1,\ldots,\M_k$ on $V$ and a weight function
$w\colon V\to\RR_{\ge0}$, let $\bar\tau^*_w$ be the weighted matroidal
fractional covering number of the family and let $\bar\nu_w$ be the maximum
$w$-weight of a set independent in all of them, both as defined in Section 10 of
\cite{ABGK2025}. For polytopes $A,B$ write $A:B$ for the least $\lambda$ with
$A\subseteq\lambda B$. Theorem 10.6 of \cite{ABGK2025} states that
\[
  \bigcap_{i\le k}P(\M_i)\ :\ P\Big(\bigcap_{i\le k}\M_i\Big)
  \ =\ \max_{w\colon V\to\RR_{\ge0}}\ \bar\tau^*_w:\bar\nu_w ,
\]
and Corollary 10.25 there states that $\bar\tau^*_w\le(k-1)\bar\nu_w$ for every
$w$ when the matroids are partition matroids. Together these give
$\bigcap_{i\le k}P(\cp_i):P(\bigcap_{i\le k}\cp_i)\le k-1$, which is the
assertion. 
\end{proof}

The first proof of Theorem~\ref{fracconj} uses, besides
Theorem~\ref{thm:partitionpolytope}, the identity
\begin{equation}\label{eq:scaling}
  \rho^*(\C)=\min\Big\{\lambda>0\ \Big|\ \tfrac1\lambda\mathbf 1_V\in P(\C)\Big\},
\end{equation}
(Observation 8.2 of \cite{ABGK2025}) valid for every complex $\C$ on a ground
set $V$ each of whose elements lies in some face of $\C$.

\begin{proof}[First proof of Theorem~\ref{fracconj}]
Write $\lambda=\Delta(H)$ and $\C=\operatorname{match}(H)$, and let the $\cp_i$
be as in \eqref{eq:dictionary}. Fix $i\le k$. By \eqref{eq:dictionary},
$\rho^*(\cp_i)\le\lambda$, so \eqref{eq:scaling} supplies a
$\lambda'\le\lambda$ with $\frac{1}{\lambda'}\mathbf 1_{E(H)}\in P(\cp_i)$. Since
$P(\cp_i)$ is closed down (Observation 1.6 of \cite{ABGK2025}) and
$\frac1\lambda\mathbf 1_{E(H)}\le\frac{1}{\lambda'}\mathbf 1_{E(H)}$, also
$\frac1\lambda\mathbf 1_{E(H)}\in P(\cp_i)$. As this holds for every $i$, the
point $\frac1\lambda\mathbf 1_{E(H)}$ lies in $\bigcap_{i\le k}P(\cp_i)$, and
Theorem~\ref{thm:partitionpolytope} gives
\[
  \tfrac1\lambda\mathbf 1_{E(H)}\in(k-1)P(\C),
  \qquad\text{that is}\qquad
  \tfrac{1}{(k-1)\lambda}\mathbf 1_{E(H)}\in P(\C).
\]
By \eqref{eq:scaling} again,
$\chi^*_e(H)=\rho^*(\C)\le(k-1)\lambda=(k-1)\Delta(H)$.
\end{proof}

Thus, Theorem~\ref{fracconj} is Conjecture~\ref{conj:polytope}, read at the
single point $\mathbf 1_{E(H)}/\Delta(H)$.

The second proof uses a theorem of F\"uredi, Kahn and Seymour (Theorem \ref{FKS}), for which we
first fix some notation.

\begin{notation*}
Let $H$ be a hypergraph, let $\F=\operatorname{match}(H)$, and let
$\vec y\colon E(H)\to\RR_{\ge0}$ be a weight function on its edges, whose total
weight we denote by $|y|=\sum_{e\in E(H)}y_e$. Write
\[
  \nu_y(H)=\max\{\vec y\cdot\mathbf 1_f\mid f\in\F\}
\]
for the maximum weight of a matching. A \emph{fractional matching} of $H$ is a
vector $x$ in
\[
  FM(H)=\Big\{x\in\RR^{E(H)}_{\ge0}\ \Big|\ \sum_{e\ni v}x_e\le1
  \ \text{ for every } v\in V(H)\Big\},
\]
the fractional matching polytope of $H$, and
\[
  \nu^*_y(H)=\max\Big\{\sum_{e\in E(H)}y_e\,x_e\ \Big|\ x\in FM(H)\Big\}
\]
is the fractional relaxation of $\nu_y$. Since $\mathbf 1_f\in FM(H)$ for every
matching $f$, we have $\nu_y(H)\le\nu^*_y(H)$.
\end{notation*}
We state the theorem of F\"uredi, Kahn and
Seymour~\cite{FurediKahnSeymour1993}. Its unweighted case $y\equiv1$, namely
$\nu^*(H)\le(k-1)\nu(H)$, is F\"uredi's theorem~\cite{Furedi1981}. It is the
passage to a general $y$ that is needed below. 

\begin{theorem}[F\"uredi--Kahn--Seymour]\label{FKS}
Let $H$ be a $k$-partite hypergraph. Then
\[
  \nu_y(H)\ \ge\ \frac{\nu^*_y(H)}{k-1}
  \qquad\text{for every } y\colon E(H)\to\RR_{\ge0}.
\]
\end{theorem}

\begin{proof}[Second proof of Theorem~\ref{fracconj}]
Write $D=\Delta(H)$, and suppose for contradiction that $\chi^*_e(H)>(k-1)D$.

By definition $\chi^*_e(H)=\rho^*(\operatorname{match}(H))$, where
$\operatorname{match}(H)$ is regarded as a hypergraph whose vertices are the
edges of $H$ and whose edges are the matchings of $H$. Writing out the
definition of $\rho^*$ for it, $\chi^*_e(H)$ is the value of the linear program
\[
  \min\Big\{\sum_{f\in\F}z_f\ \Big|\ z\ge0,\ \ \sum_{f\ni e}z_f\ge1
  \ \text{ for every } e\in E(H)\Big\},
\]
which has one variable for each matching and one constraint for each edge of
$H$. Its dual interchanges the two, having one variable $y_e$ for each edge of
$H$ and one constraint for each matching:
\[
  \max\Big\{\,|y|\ \Big|\ \vec y\in\RR^{E(H)}_{\ge0},\ \ \sum_{e\in f}y_e\le1
  \ \text{ for every } f\in\F\Big\}.
\]
Both programs are feasible. For the primal, give every edge of $H$ a colour of
its own, that is $z_{\{e\}}=1$ for each $e\in E(H)$ and $z_f=0$ for every other
matching. This is feasible because a single edge is a matching. For the dual,
$\vec y=0$ is feasible. Hence both optima are finite and attained, and by the
duality theorem of linear programming they are equal. Since the dual constraints
say that every matching has $\vec y$-weight at most $1$, that is
$\nu_y(H)\le1$, we obtain
\begin{equation}\label{eq:dualchi}
  \chi^*_e(H)=\max\big\{\,|y|\ \big|\ \vec y\in\RR^{E(H)}_{\ge0},\ \nu_y(H)\le1\big\}.
\end{equation}
By assumption the right-hand side of \eqref{eq:dualchi} exceeds $(k-1)D$, so
some $\vec y\in\RR^{E(H)}_{\ge0}$ attaining it satisfies
\begin{equation}\label{eq:star}
\begin{gathered}
  \vec y\cdot\mathbf 1_f\le1\ \text{ for every } f\in\F
  \quad\big(\text{in other words } \nu_y(H)\le1\big),\\
  \text{and}\qquad |y|>(k-1)D .
\end{gathered}
\end{equation}

Now let $\vec w=\vec 1_{E(H)}/D$, the vector giving every edge of $H$ the same
weight $1/D$. Every vertex of $H$ lies on at most $D$ edges, so
$\sum_{e\ni v}w_e=\deg(v)/D\le1$ for every vertex $v$, and $\vec w$ is therefore
a fractional matching. Since $\nu^*_y(H)$ is the maximum of
$\sum_{e\in E(H)}y_e\,x_e$ over all fractional matchings $x$, taking $x=\vec w$
gives
\begin{equation}\label{eq:uniform}
  \nu^*_y(H)\ \ge\ \sum_{e\in E(H)}y_e\cdot\frac1D\ =\ \frac{|y|}{D}\ >\ k-1 ,
\end{equation}
the last step by \eqref{eq:star}. Theorem~\ref{FKS} now yields
\[
  \nu_y(H)\ \ge\ \frac{\nu^*_y(H)}{k-1}\ >\ 1,
\]
contradicting \eqref{eq:star}.
\end{proof}

\noindent
Two conclude, two remarks on the use of Theorem~\ref{FKS}:
\begin{itemize}
    \item Corollary 10.25 in \cite{ABGK2025} is derived from Theorem \ref{FKS}, so both proofs of Theorem~\ref{fracconj} rest in the end on that theorem.
    \item F\"uredi's unweighted theorem would not suffice. At $y\equiv\mathbf 1$ the same
argument gives only $|E(H)|\le(k-1)\Delta(H)\,\nu(H)$, which applied to all
sub-hypergraphs bounds $\max_F|F|/\nu(F)$, and that quantity is a lower bound
for $\chi^*_e(H)$, not an upper one.
\end{itemize}

\bigskip

\noindent
{\bf Declaration of AI use.} The authors used Claude (Anthropic) in developing some of the arguments presented in this paper. Before enlisting AI we had Theorem \ref{thm:main} for $d_i=2$, with a similar argument. All proofs have been independently verified by the authors, who take full responsibility for their correctness.

\bibliographystyle{abbrvnat}
\bibliography{references}

\end{document}